\documentclass{amsart}
\usepackage[T1]{fontenc}
\usepackage{newtxtext}

\newtheorem{theorem}{Theorem}[section]
\newtheorem{lemma}[theorem]{Lemma}

\theoremstyle{definition}
\newtheorem{definition}[theorem]{Definition}

\theoremstyle{remark}

\numberwithin{equation}{section}

\begin{document}

\title[Fractional differential equation with deviated argument]{Method of semi-discretization for solving fractional differential equation with deviated argument}


\author{Rajib Haloi*}
\address{Department of Applied Sciences, School of Engineering, Tezpur University, Sonitpur, Assam, Pin 784028}
\curraddr{}
\email{rajib.haloi@gmail.com}
\thanks{}

\author{ Monuj Gogoi}
\address{Department of Applied Sciences, School of Engineering, Tezpur University, Sonitpur, Assam, Pin 784028}
\curraddr{}
\email{mgogoi096@gmail.com }
\thanks{*corresponding author's email: rajib.haloi@gmail.com}

\subjclass[2020]{26A33, 34K37, 47D06, 65M12}

\keywords{Strong solution; Riemann-Liouville fractional derivative; Existence and uniqueness; Semi- discretization method.}




\begin{abstract}
In this manuscript, we study an initial value problem for a fractional differential equation with deviating argument in a Banach space equipped with a uniformly convex dual. Using semi-discretization method, we prove the existence and uniqueness of a strong solution to the problem. An example is provided to demonstrate the applicability of the theoretical results.
\end{abstract}
\maketitle

\section{\textbf{Introduction}}
Fractional differential equations (FDEs) are a generalization of classical differential equations in which derivatives are taken to non-integer (fractional) orders. These equations provide a powerful framework for modeling systems that exhibit memory and hereditary properties, which are common in various fields such as viscoelasticity, control theory, anomalous diffusion and bioengineering. For further details, see the references given below and cited therein \cite{D3, I. Podlubny, D2, Zhou, D.1}.
\\
\indent
Differential equations with deviating arguments involve the evaluation of the unknown function and its derivative at different values of their argument. This feature enables them to describe systems where the present state depends on past or future states, thereby introducing delay or advance effects. Such equations play an important role in various fields of science and technology because they can effectively represent the behavior of complex systems. For example, in automatic control theory, they are used to model systems with delayed feedback and in the study of self-oscillating systems. In economics, they appear in long-term planning models where future outcomes are influenced not only by current conditions but also by past decisions and investments. Furthermore, these equations are valuable in various biological
studies, including population dynamics. Further details can be found in \cite{Gal1, Gal2, Elsgolc, Haloi1, Haloi2, Pandey1} and the references therein.
\\
\indent
Rothe’s method, first introduced by Rothe in 1930 ~\cite{Rothe}, has played a significant role in solving a broad spectrum of mathematical problems. Over the years, it has gained wide acceptance among researchers for solving various types of differential equations. Its utility is especially prominent in the study of both integer and fractional order differential equations, as reflected in several works \cite{Ba1, Ba2, Ba3} and related references. Rothe employed time discretization in developing his method, which is why it is also referred to as the semidiscretization method or the method of lines. Known for its reliability and practical value, Rothe’s method serves as an efficient numerical approach for approximating solutions to partial differential equations.

The fundamental principle behind the method is the discretization of the time domain using a suitable scheme, where the problem is evaluated at uniformly space time intervals. The solution across the entire time span is then approximated using linear interpolation. These successive approximations are collectively referred to as Rothe’s functions. This method simplifies time-dependent problems by converting them into a sequence of easier to solve problems and the final solution is obtained by analysing the limit of these approximations.

 Originally developed to solve parabolic differential equations in a single spatial dimension ~\cite{Rothe}, Rothe’s method has since been extended to a wide range of other mathematical frameworks. For example, Ladyzhenskaya ~\cite{O.} applied it to study second-order quasilinear and linear parabolic equations, while Rektorys utilized the method to solve boundary value problems and to construct smooth solutions for certain differential equation ~\cite{K.}. For an in depth study of Rothe’s method and its applications, readers are directed to \cite{D.1, Chaoui,Guezzane, Rektorys, Kacur, D., D.2, Youcef}.
\\
\indent
In 2010, Ashyralyev \cite{ashyralyev} examined an initial value problem involving the Riemann–Liouville fractional derivative of order one-half and a strongly positive operator and established its well-posedness. This problem is closely related to the classical Basset problem~\cite{basset}, which arises in fluid dynamics when describing the unsteady motion of a particle accelerating in a viscous fluid under the influence of gravity. Since then, numerous studies have been devoted to fractional integro-differential equations, both analytically and numerically. Thabet and Dhakne~\cite{thabet} investigated stability, existence, and uniqueness of solutions for equations with the Caputo derivative in Banach spaces, applying the Darbo–Sadovskii fixed point theorem and Hausdorff’s measure of non-compactness. Zhao et al. \cite{zhao} applied piecewise polynomial collocation methods to equations with weakly singular kernels, while Guo et al.\cite{guo} established sufficient conditions for existence and uniqueness of nonlinear problems under boundary conditions using fixed point theorems. Awawdeh et al.~\cite{awawdeh} developed an analytical technique based on the homotopy analysis method to address a specific class of fractional integro-differential equations.\\
\indent
In this study, our aim is to establish the existence and uniqueness of a strong solution to the following semi-linear fractional differential equation with deviated arguments,
\begin{equation*}
    \dfrac{du}{dt}+ D_\alpha {u(t)}+Au(t)=g(t,u(t),u(h(t,u(t)))),\ 0<t<T, \tag{1}\\
 \end{equation*}
 \begin{equation*}
    u(0)=0, \tag{2}
\end{equation*}
in a Banach space $B$ with a uniformly convex dual space $B^*$. The operator $-A$ is taken to be the infinitesimal generator of an analytic semigroup of contractions on $B$. The derivative $D_\alpha$, with the order $\alpha \in (0,1)$, refers to the Riemann-Liouville fractional derivative. The nonlinear continuous function  $g:[0,T]\times B \times B \rightarrow B$ and $h:[0,T] \times B \rightarrow [0,T]$ are assumed to satisfy appropriate growth conditions with respect to their arguments, which will be detailed in the following section.
\\
\indent
Although fractional differential equations have been widely studied but the problems with deviating arguments in Banach space and the use of semi-discretization methods to establish strong solutions remain unexplored. This study addresses this gap by employing a semi- discretization approach to prove the existence and uniqueness of strong solutions, thereby advancing the theoretical framework of fractional differential equations with deviating arguments.
\\
\indent
The paper is divided into five sections. Section 2 introduces the basic definitions of fractional derivatives and integrals, along with some key lemmas and assumptions. In Section 3, we develop important estimates and discuss the discretization method. Section 4 contains the main proof for the existence of a solution. Finally, Section 5 provides an example to show how the theoretical results can be applied.

\section{\textbf{Assumptions and preliminaries}}
In this section, we briefly present some necessary definitions, preliminary results and fundamental definitions from fractional calculus. Additionally, we introduce several lemmas and assumptions that will be utilized in the subsequent analysis.

\begin{definition} \cite{Zhou}
For a function $g: L^1((0,T), B)$, the Riemann–Liouville fractional integral of order
$\alpha >0$ is defined as follows 
     \begin{equation*}
    I^\alpha p(t)=\dfrac{1}{\Gamma(\alpha)}\int_0^t \dfrac{p(x)}{(t-x)^{1-\alpha}}dx,\ t>0.
    \end{equation*}   
\end{definition}

\begin{definition} \cite{Zhou}
    The Riemann–Liouville fractional derivative of order $0<\alpha <1$  of a function $g: L^1((0,T), B)$ is given by the following defintion
    \begin{equation*}
       D_\alpha p(t)=\dfrac{1}{\Gamma(1-\alpha)}\dfrac{d}{dt}\int_0^t \dfrac{p(x)}{(t-x)^{\alpha}}dx 
    \end{equation*}.
\end{definition}

\begin{lemma} \cite{18}
Suppose that $-A$ generates a $C_0$  semigroup of contractions on a Banach space. Then the operator $A$ is said to be m -accretive provided that the two conditions below hold:
\\
    (i) For all $x \in D(A)$, the inequality $\langle Ax, J(x) \rangle \geq 0$ holds,  where $J$ denotes the duality mapping.\\
    (ii) For every $\lambda >0$, $R(I+\lambda A)=B$.
\end{lemma}

\begin{lemma} \cite{17}
Let us introduce the sequence $c_j$ as $c_j = (j+1)^{1 - \alpha} - j^{1 - \alpha}$, \\ $j = 1, 2, \dots$ \\
\begin{enumerate}
    \item $c_j > c_{j+1}$, $j = 1, 2, \dots$
    \item $c_0 = 1.$
    \item Given $0 < \alpha < 1$ and any non-negative integer $j$, then there is a constant $C_\alpha>0$, which depends only on $\alpha$, for which the following inequality holds,
    \[
    (j + 1)^\alpha - j^\alpha \leq C_\alpha (j + 1)^{\alpha - 1},
    \]
    where $C_\alpha = \max \left\{ 1, \alpha 2^{1 - \alpha} \right\}$.
\end{enumerate}
\end{lemma}

\begin{lemma}\cite{16}
    Suppose that the sequences $f_n, \ g_n \ \text{and} \ h_n$ are all nonnegative and 
    \begin{equation*}
        f_n \leq g_n + \sum_{0\leq i<n}h_if_i \ \ \text{for}\ n\geq 0,
    \end{equation*}
    then
    \begin{equation*}
         f_n \leq g_n + \sum_{0\leq i<n}g_ih_i \text{exp}\Bigg(\sum_{i<j<n}h_j\Big)\ \ \text{for}\ n\geq 0.
    \end{equation*}
\end{lemma}

\begin{lemma} \cite{D.1}
     Let $g(t)$ be a continuous, positive and monotonically increasing function on $[0,T]$ and $x(t)$ be a non-negative function that is continuous (or piecewise continuous) on $(0,T]$. Assume there exist constants $M_1>0, \ M_2>0$ and $\alpha$ with $0<\alpha<1$ such that 
\begin{equation*}
x(t) \leq M_1g(t) + M_2 \int_0^t \frac{x(s)}{(t-s)^\alpha} ds, \quad 0 \leq t \leq T,
\end{equation*}
then there is a constant $C$ for which,
\[
x(t) \leq Cg(t).
\]
\end{lemma}

The following hypothesis is considered.
\\\\
\indent
\textbf{(H1)} Assume that $g : [0, T] \times B \times B\to B$ is continuous and satisfies a Lipschitz condition
\[
\|g(t_1,x_1,y_1) - g(t_2,x_2,y_2)\| \leq L_g (|t_1 - t_2|+\|x_1-x_2\|+\|y_1-y_2\|),
\]
for all $t_1, t_2 \in [0, T]$ and $x_1,\ x_2,\ y_1,\ y_2 \in B$, where $L_g \geq 0$ remains constant.
\\\\
\indent
\textbf{(H2)} The map $h:[0,T]\times B \rightarrow [0,T]$ satisfies
\[
\|h(t_1,x_1) - h(t_2,x_2)\| \leq L_h (|t_1 - t_2|+\|x_1-x_2\|),
\]
for all $t_1,\ t_2 \in [0, T]$ and $x_1,\ x_2 \in B$, where $L_h \geq 0$ remains constant.
\\\\
\indent
\textbf{(H3)} $(I + A)^{-1}$ is compact.
\\\\
\indent
\textbf{(H4)} $-A$ generates a $C_0$- semigroup of contractions.
\\\\
\textbf{Remark 1:} Let $x_1,\ x_2\in B$ and $t_1,\ t_2\in [0,T],$ then we have 
\begin{align*}
    ||x_1(h(t_1,x_1))-x_2(h(t_2,x_2))||&\leq L_1\Big(|h(t_1,x_1)-h(t_2,x_2)|\Big)\\
    &\leq L_1[L_h (|t_1 - t_2|+\|x_1-x_2\|)\\
    &\leq L(|t_1 - t_2|+\|x_1-x_2\|)
\end{align*}

\section{\textbf{Scheme for Discretization and  and A Priori Analysis}}
Here, we apply a time discretization technique to approximate the system. Furthermore, we establish the convergence of the approximate solution to that of equation $(1)\ \text{and}\ (2)$ by utilizing corresponding results derived for the discrete version of the original system.\\
\indent
We employ Rothe’s time discretization method by partitioning the interval 
$[0,T]$ into $n$ equal subintervals, each of length $h_n=\frac{T}{n}.$ The discrete time points are given by $t_i^n = i h_n$, for $i = 1, \dots, n$.
At each discrete time level
$t=t_i^n$, the Riemann–Liouville fractional derivative is approximated (see \cite{19}) as
\begin{equation}
D_\alpha u(t_i^n) \approx \frac{1}{\Gamma(2 - \alpha)} \sum_{j=1}^i c_{i-j} \frac{u_j^n - u_{j-1}^n}{h_n} h_n^{1 - \alpha} \tag{3}
\end{equation}

\begin{equation*}
= \sum_{j=1}^i (u_j^n - u_{j-1}^n) d_{j}^{i,n},
\end{equation*}

where $c_i = (i + 1)^{1 - \alpha} - i^{1 - \alpha}$ and $d_{j}^{i,n} = c_{i - j}\dfrac{h_n^{- \alpha}}{\Gamma(2 - \alpha)}$.
\\

In $t = t_j^n$, we substitute Eqs. (1)–(2) with the following approximate equations: 
\begin{equation}
\frac{u_j^n - u_{j-1}^n}{h_n} + D_\alpha u_j^n + Au_j^n  = g_{j-1}^n, \tag{4}
\end{equation}
\begin{equation}
u_0^n = 0, \tag{5}
\end{equation}

where, $g_j^n=g(t_j^n, u_j^n, {u'}_j^n), \ u_j^n=u(t_j^n), \ {u'}_j^n=u(h(t_j^n, u_j^n)) \ \text{and} \ g_0=g^n(0,0,u(h(0,0))).$
\\\\
\indent
The existence of a unique $u_j^n\in D(A)$ that satisfies equations (4)–(5) follows from the m-accretivity of the operator $A$.
\\

Now, we introduce the Rothe's sequence, which maps from $[0,T]$ into $D(A)$ as
\[
Z^n(t) = 
\begin{cases}
u_0, & t = 0, \\
u_{j-1}^n + \frac{t - t_{j-1}^n}{h_n} \left(u_j^n - u_{j-1}^n\right), & t \in (t_{j-1}^n, t_j^n].
\end{cases}
\]
\\\\
Before establishing the main result, we present some preliminary results required for the proof.

\begin{lemma}
    Assume that assumptions $\boldsymbol{(H1)-(H4)}$ are fulfilled. The estimate
    \[
\|u_j^n\| \leq C_1,\  j=1,2,\ldots,n
\]
holds for some constant
$C_1>0$, which is independent of $n,i\ \text{and}\ h.$
\end{lemma}
\begin{proof}
    By setting $j=1$ in equation (4), we obtain
\[
\frac{u_1^n - u_0^n}{h_n} + Au_1^n + D_\alpha u_1^n = g_0^n,
\]
or
\[
\frac{u_1^n - u_0^n}{h_n} + Au_1^n + \frac{1}{\Gamma(2 - \alpha)} \frac{u_1^n - u_0^n}{h_n} h_n^{1 - \alpha} = g_0^n.
\]

Rewriting the equation above yields,
\[
\left(1 + \frac{h_n^{1 - \alpha}}{\Gamma(2 - \alpha)}\right) u_1^n + h_n Au_1^n = h_n g_0^n.
\]
By applying the accretivity of $A$, we get
\[
\left(1 + \frac{h_n^{1 - \alpha}}{\Gamma(2 - \alpha)}\right) \|u_1^n\| \leq h_n \|g_0^n\|.
\]
Since $\left(1 + \frac{h_n^{1 - \alpha}} {\Gamma(2 - \alpha)}\right) > 1$, we have 
\[\|u_1^n\| \leq h_n \|g_0^n\|.
\]
For \( j \geq 2 \), applying (3) in (4), we obtain
\begin{equation*}
    \begin{aligned}
        \frac{u_j^n - u_{j-1}^n}{h_n} + Au_j^n + D_\alpha u_j^n &= g_{j-1}^n
        \\
        \implies u_j^n + h_n A u_j^n + h_n d_j^{j,n}u_j^n &= u_{j-1}^n + h_n g_{j-1}^n + h_n \sum_{i=1}^{j-1} (d_{i+1}^{j,n} - d_i^{j,n}) u_i^n
         \\
        \implies \left(1 + h_n d_j^{j,n} \right) u_j^n + h_n Au_j^n &= u_{j-1}^n + h_n g_{j-1}^n + h_n \sum_{i=1}^{j-1} \left( d_{i+1}^{j,n} - d_i^{j,n} \right) u_i^n.
        \end{aligned}
\end{equation*}
By employing  the accretivity of \( A \) and the inequality \( \| u_j^n \| \leq (1 + h_n d_j^{j,n}) \| u_j^n \| \), we obtain
\begin{equation*}
    \begin{aligned}
\| u_j^n \| & \leq \| u_{j-1}^n \| + h_n \| g_{j-1}^n \| + h_n \sum_{i=1}^{j-1} \left( d_{i+1}^{j,n} - d_i^{j,n} \right) \| u_i^n \|
 \\
& \leq \| u_{j-1}^n \| + h_n \Big[L_g\{|t_{j-1}^n|+||u_{j-1}^n-u_0||+L_h(|t_{j-1}^n|+||u_{j-1}^n-u_0||)\}+||g_0||\Big] 
\\
&+ h_n \sum_{i=1}^{j-1} \left( d_{i+1}^{j,n} - d_i^{j,n} \right) \| u_i^n \|
\\
&=\| u_{j-1}^n \| + h_n \Big[L_g|t_{j-1}^n|(1+L_h)+||g_0||\Big]+h_nL_g||u_{j-1}^n-u_0||(1+L_h) 
\\
&+ h_n \sum_{i=1}^{j-1} \left( d_{i+1}^{j,n} - d_i^{j,n} \right) \| u_i^n \|
\\
&\leq h_n\Big(||g_0||+L_g|t_{j-1}^n|(1+L_h)\Big)+\Big(1+L_g(1+L_h)h_n+h_n(d^{j,n}_j-d^{j,n}_{j-1})\Big)||u_{j-1}^n||
\\
& +h_n\sum_{i=1}^{j-2}\Big(d^{j,n}_{i+1}-d^{j,n}_i\Big)||u_i^n||.
\end{aligned}
\end{equation*}

By Lemma 2.5, there exists a constant $C_1>0$ such that 
\begin{equation*}
    ||u_j^n||\leq C_1.
\end{equation*}

\end{proof}

\begin{lemma} Assume that the assumptions $\boldsymbol{(H1)-(H4)}$ are fulfilled. Then, there exists a constant \( C_2 >0\), independent of \( j, h \) and \( n \), for which the following inequality is satisfied,
\[
\| \dfrac{u_j^n-u_{j-1}^n}{h_n} \| \leq C_2, \quad j = 1, 2, \ldots, n.
\]
\end{lemma}

\begin{proof}
    Taking $j=1$
    \begin{equation*}
        \begin{aligned}
            &\dfrac{u_1^n-u_0^n}{h_n}+Au_1^n+\frac{1}{\Gamma(2 - \alpha)} \frac{u_1^n - u_0^n}{h_n} h_n^{1 - \alpha} = g_0^n
            \\
\implies &\left(1 + \frac{h_n^{1 - \alpha}}{\Gamma(2 - \alpha)}\right) \frac{u_1^n-u_0^n}{h_n} + Au_1^n = g_0^n\\
        \end{aligned}
    \end{equation*}
    By using accretivity of $A$, we have
    \[
    ||\frac{u_1^n-u_0^n}{h_n}||\leq || g_0^n||,
    \]
for $j\geq 2$, subtracting the equation $(4)$ for $j-1$ from the equation $(4)$ for $j$, we have
\begin{equation}
    \frac{u_j^n - u_{j-1}^n}{h_n} + Au_j^n -Au_{j-1}^n+  D_\alpha u_j^n-D_\alpha u_{j-1}^n = \frac{u_{j-1}^n - u_{j-2}^n}{h_n} +g_{j-1}^n- g_{j-2}^n. \tag{6}
\end{equation}
\indent
Employing the result from $(3)$ in $(6)$, we obtain
\begin{equation*}
\begin{aligned}
    &\frac{u_j^n - u_{j-1}^n}{h_n} + Au_j^n -Au_{j-1}^n+ \frac{h_n^{1 - \alpha}}{\Gamma(2 - \alpha)} \frac{u_j^n - u_{j-1}^n}{h_n}\\
    &= \frac{u_{j-1}^n - u_{j-2}^n}{h_n} +\frac{1}{\Gamma(2 - \alpha)} \sum_{i=1}^{j-1} c_{j-1-i} \frac{u_i^n - u_{i-1}^n}{h_n} h_n^{1 - \alpha} 
    \\
    & - \frac{1}{\Gamma(2 - \alpha)} \sum_{i=1}^{j-1} c_{j-i} \frac{u_i^n - u_{i-1}^n}{h_n} h_n^{1 - \alpha}+g_{j-1}^n- g_{j-2}^n.
\end{aligned}
\end{equation*}

Thus,
\begin{equation*}
\begin{aligned}
   \Big(1+\frac{h_n^{1-\alpha}}{\Gamma(2-\alpha)}\Big) \frac{u_j^n - u_{j-1}^n}{h_n} + Au_j^n -Au_{j-1}^n &= \Big(1+(c_0-c_1)\frac{h_n^{1-\alpha}}{\Gamma(2-\alpha)}\Big) \frac{u_{j-1}^n - u_{j-2}^n}{h_n}
    \\
    &+ \frac{1}{\Gamma(2 - \alpha)} \sum_{i=1}^{j-2} (c_{j-1-i}-c_{j-i}) \frac{u_i^n - u_{i-1}^n}{h_n} h_n^{1 - \alpha} \\
   & + g_{j-1}^n- g_{j-2}^n.
\end{aligned}
\end{equation*}

By applying the accretivity of $A$, along with assumptions $\boldsymbol{(H1) \ \text{to}\ (H4)}$ and Lemma (3.1), we obtain
\begin{equation*}
\begin{aligned}
   &\left\|\frac{u_j^n - u_{j-1}^n}{h_n}\right\|
   \\ & \leq  \Big(1+(c_0-c_1)\frac{h_n^{1-\alpha}}{\Gamma(2-\alpha)}\Big) \left\| \frac{u_{j-1}^n - u_{j-2}^n}{h_n}\right\| + \left\| g_{j-1}^n- g_{j-2}^n\right\|
    \\
    &+ \frac{1}{\Gamma(2 - \alpha)} \sum_{i=1}^{j-2} (c_{j-1-i}-c_{j-i}) \left\|\frac{u_i^n - u_{i-1}^n}{h_n}\right\| h_n^{1 - \alpha}\\
    & \leq \Big(1+(c_0-c_1)\frac{h_n^{1-\alpha}}{\Gamma(2-\alpha)}\Big) \left\| \frac{u_{j-1}^n - u_{j-2}^n}{h_n}\right\| + L_g\{ |t_{j-1}^n- t_{j-2}^n|+\left\| u_{j-1}^n-u_{j-2}^n \right\|
    \\
    &+L_h(|t_{j-1}^n- t_{j-2}^n|+\left\| u_{j-1}^n-u_{j-2}^n \right\|)\} + \frac{1}{\Gamma(2 - \alpha)} \sum_{i=1}^{j-2} (c_{j-1-i}-c_{j-i}) \left\|\frac{u_i^n - u_{i-1}^n}{h_n}\right\| h_n^{1 - \alpha}\\
    &\leq \Big(1+(c_0-c_1)\frac{h_n^{1-\alpha}}{\Gamma(2-\alpha)}\Big) \left\| \frac{u_{j-1}^n - u_{j-2}^n}{h_n}\right\| + L_g(1+L_h)|t_{j-1}^n-t_{j-2}^n|\\
    &+L_g(1+L_h)h_n\left\| \frac{u_{j-1}^n - u_{j-2}^n}{h_n}\right\|+ \frac{1}{\Gamma(2 - \alpha)} \sum_{i=1}^{j-2} (c_{j-1-i}-c_{j-i}) \left\|\frac{u_i^n - u_{i-1}^n}{h_n}\right\| h_n^{1 - \alpha}
    \\
    &\leq \Big(1+(c_0-c_1)\frac{h_n^{1-\alpha}}{\Gamma(2-\alpha)}+L_g(1+L_h)h_n\Big) \left\| \frac{u_{j-1}^n - u_{j-2}^n}{h_n}\right\|+L_g(1+L_h)|t_{j-1}^n-t_{j-2}^n|\\
    &+ \frac{1}{\Gamma(2 - \alpha)} \sum_{i=1}^{j-2} (c_{j-1-i}-c_{j-i}) \left\|\frac{u_i^n - u_{i-1}^n}{h_n}\right\| h_n^{1 - \alpha}.
\end{aligned}
\end{equation*}

Therefore, by applying Lemma 2.3, we obtain
\begin{equation*}
    \left\|\frac{u_j^n-u_{j-1}^n}{h_n}\right\| \leq C_2.
\end{equation*}
\end{proof}

\begin{lemma}
    Assuming that the assumption $ \boldsymbol{(H1)-(H4)}$ hold. Then there exist constants $C_3>0$ and $C_4>0$ which are independent of $j$, $h$ and $n$ such that
\[
\|D_\alpha u_j^n\| \leq C_3 \quad \text{and} \quad \|Au_j^n\| \leq C_4, \quad \text{for } j=1,2,\ldots,n.
\]
\end{lemma}

\begin{proof}
Since, 
\[
D_\alpha u_j^n = \frac{1}{\Gamma(2 - \alpha)} \sum_{i=1}^{j} c_{j-i} \frac{u_i^n-u_{i-1}^n}{h_n} h_n^{1 - \alpha}.
\]

From Lemma 2.4 and Lemma 3.2, we obtain:
\[
\begin{aligned}
\|D_\alpha u_j^n\| 
&\leq \frac{C_\alpha C_2}{\Gamma(2 - \alpha)} \sum_{i=1}^{j} \frac{h_n}{[{(j - i + 1) h_n}]^\alpha} \\
&\leq \frac{C_\alpha C_2}{\Gamma(2 - \alpha)} \sum_{i=1}^{j} \int_{t_{i-1}^n}^{t_i^n} \frac{ds}{(t_j^n - s)^\alpha} \\
&\leq \frac{C_\alpha C_2}{\Gamma(2 - \alpha)} \int_{0}^{t_j^n} \frac{ds}{(t_j^n - s)^\alpha} \\
&\leq \frac{C_\alpha C_2 T^{1 - \alpha}}{(1 - \alpha) \Gamma(2 - \alpha)} = C_3.
\end{aligned}
\]

From the triangle inequality, equation ($4$) and Lemma $3.1$, we obtain:
\[
\|Au_j^n\| \leq \|g_j^n\| + \left\|\frac{u_j^n-u_{j-1}^n}{h_n}\right\| + \|D_\alpha u_j^n\| \leq C_4.
\]
\end{proof}

Now, we define a sequence of function $Y^n : [0,T] \to D(A)$ as follows
\[
Y^n(t) = 
\begin{cases}
0, & t = 0, \\
u_j^n, & t \in (t_{j-1}^n, t_j^n].
\end{cases}
\]
\\
\textbf{Remark 1.} From Lemma 3.1 and Lemma 3.2, it follows that $Z^n(t)$ is uniformly Lipschitz continuous on $(0,T]$ and $Z^n(t)-Y^n(t) \rightarrow 0$ in $B$ as $n \rightarrow \infty$ on $(0,T]$. Moreover, the sequences $Z^n(t)$ and $Y^n(t)$ remain uniformly bounded in $B$.\\

Next, we introduce a sequence of step function $\bar{D}_\alpha Z^n : [0,T] \to B$ as
\[
\bar{D}_\alpha Z^n(t) = 
\begin{cases}
0, & t = 0, \\
\left( \sum_{i=1}^{j} c_{j-i} \frac{(u_i^n - u_{i-1}^n)}{h_n} \frac{h_n^{1-\alpha}}{\Gamma(2 - \alpha)} \right), & t \in (t_{j-1}^n, t_j^n].
\end{cases}
\]
\\
\begin{lemma}
    $\|\bar{D}_\alpha Z^n(t) - D_\alpha Z^n(t)\| \to 0$  as $n \to \infty$, uniformly on $(0, T]$.
\end{lemma} 

\begin{proof}
    For each $t$, there exists a $j$ satisfying $t \in (t_{j-1}^n, t_j^n]$. Thus

\begin{equation*}
  \begin{aligned}
      &\left\| \bar{D}_\alpha Z^n(t) - D_\alpha Z^n(t) \right\|\\
      &= || \sum_{i=1}^{j} c_{j-i} \frac{u_i^n - u_{i-1}^n}{h_n} \frac{h_n^{1-\alpha}}{\Gamma(2 - \alpha)} - \frac{1}{\Gamma(2 - \alpha)} \sum_{i=1}^{j-1} \frac{u_i^n - u_{i-1}^n}{h_n} [ (t - t_{i-1}^n)^{1 - \alpha} - (t - t_i^n)^{1 - \alpha} ] \\
      & - \frac{u_j^n - u_{j-1}^n}{h_n} \frac{(t - t_{j-1}^n)^{1 - \alpha}}{\Gamma(2 - \alpha)} 
      || \\
      &\leq \frac{1}{\Gamma(2 - \alpha)} \sum_{i=1}^{j-1} \left\| \frac{u_i^n - u_{i-1}^n}{h_n} \right\|  \left[ (t - t_{i-1}^n)^{1 - \alpha} - (t - t_i^n)^{1 - \alpha}  -  ((j - i + 1)h_n)^{1 - \alpha} + ((j - i)h_n)^{1 - \alpha} \right]\\
      &+ \frac{1}{\Gamma(2 - \alpha)} \left\| \frac{u_j^n - u_{j-1}^n}{h_n} \right\| [ h_n^{1 - \alpha} - (t - t_{j-1}^n)^{1 - \alpha}]\\
      &\leq \frac{C}{\Gamma(2 - \alpha)} \left[ t^{1 - \alpha} - (t - t_{j-1}^n)^{1 - \alpha} - (t_j^n)^{1 - \alpha} - h_n^{1 - \alpha} \right]\\
      & +\frac{C}{\Gamma(2 - \alpha)} \left[ h_n^{1 - \alpha} - (
      t-t_{j-1}^n)^{1 - \alpha}  \right]\\
      &\leq \frac{2C}{\Gamma(2 - \alpha)} \left[ h_n^{1 - \alpha} - (t - t_{j-1}^n)^{1 - \alpha} \right] 
     + \frac{C}{\Gamma(2 - \alpha)} \left[ (t_j^n)^{1 - \alpha} - t^{1 - \alpha} \right]\\
     &\leq \frac{2C}{\Gamma(2 - \alpha)} h_n^{1 - \alpha} + \frac{C}{\Gamma(2 - \alpha)} \left[ (t_j^n) - t \right]^{1-\alpha} \\
     &\leq \frac{3C}{\Gamma(2 - \alpha)} h_n^{1 - \alpha} \to 0 \quad \text{as } n \to \infty.
  \end{aligned}  
  \end{equation*}
\end{proof}

\begin{lemma} A subsequence $\{Z^{n_k}\}$ of $\{Z^n\}$ exists, along with a function $u : [0,T] \to D(A)$ s.t. $Z^{n_k} \to u$ in $C([0,T],B)$ and $A Y^{n_k}(t) \to Au(t)$ uniformly in $B$ as $n \to \infty$. Moreover, $Au(t)$ is weakly continuous.
\end{lemma}
\begin{proof}
    Refer to the proof of Theorem 2.1 and Lemma 2.3 in \cite{Ba2}.
\end{proof}

\begin{lemma}
    One can extract a subsequence $\{Z^{n_k}\}$ of $\{Z^n\}$ in such a way that $\frac{d^-}{dt}Z^{n_k} \rightharpoonup \frac{du}{dt}$, $D_\alpha Z^{n_k} \rightharpoonup D_\alpha u$ in $L^2([0,T],B)$ when $n \to \infty$.
\end{lemma} 

\begin{proof} 
Due to the uniformly bounded of $D_\alpha Z^n(t)$ in $L^2([0,T],B)$, there is a subsequence $D_\alpha Z^{n_k}(t)$ and a function $\psi \in L^2([0,T],B)$ such that
\[
D_\alpha Z^{n_k} \rightharpoonup \psi \text{ in } L^2([0,T],B).
\]

Let $\phi^n : [0,T] \to B$ be defined as follows
\[
\phi^n(t) = I^{1 - \alpha} Z^n(t) = \frac{1}{\Gamma(1 - \alpha)} \int_0^t \frac{Z^n(s)}{(t - s)^\alpha} ds.
\]

 We have $Z^n(t) = u_0^n + \frac{(t-t_0^n)}{h_n}(u_1^n-u_0^n)=\frac{t}{h_n}u_1^n$, for $t \in (0, t_1^n)$, therefore
\[
\phi^n(t) = \frac{1}{\Gamma(1 - \alpha)} \frac{u_1^n}{h_n}  \int_0^{t} \frac{s}{(t-s)^\alpha}\, ds 
= \frac{1}{\Gamma(3 - \alpha)}  \frac{u_1^n-u_0^n}{h_n} t^{2 - \alpha}.
\]

As $\frac{u_1^n-u_0^n}{h_n}$ is bounded, we have $\phi^n(0_+) = 0$ for all $n$.
\\\\
\indent
For any $x^* \in B^*$, we find that
\[
\langle \phi^{n_k}(t), x^* \rangle = \int_0^t \langle D_\alpha Z^{n_k}(s), x^* \rangle ds.
\]
\indent
As $Z^{n_k} \to u$ in $C([0,T],B)$, 
\[
\phi^{n_k}(t) \to \frac{1}{\Gamma(1-\alpha)} \int_0^t \frac{u(s)}{(t-s)^\alpha} ds, \ k \to \infty.
\]
\indent 

Hence, taking the limit as $k \to \infty$, we get
\[
\left\langle \frac{1}{\Gamma(1 - \alpha)} \int_0^t \frac{u(s)}{(t - s)^\alpha} ds, x^* \right\rangle = \int_0^t \left\langle  \psi(s), x^* \right\rangle  ds.
\]

Thus
\[
\psi(t) = \frac{1}{\Gamma(1 - \alpha)} \frac{d}{dt} \int_0^t \frac{u(s)}{(t - s)^\alpha} ds.
\]

Likewise, it can be shown that $\frac{d^-}{dt}Z^{n_k} \rightharpoonup \frac{du}{dt}$ in $L^2([0,T],B)$.
\end{proof}

\textbf{Remark 2.} As $n \to \infty$, $ \ \bar{D}_\alpha Z^n \rightharpoonup D_\alpha u$ in $L^2([0,T],B)$.\\

Define $g^n(t)$ to be a sequence of step functions given by
\[
g^n(t) = 
\begin{cases}
g(0), & t = 0, \\
g(t_j^n, u_j^n, {u'}_j^n), & t \in (t_{j-1}^n, t_j^n].
\end{cases}
\]

\begin{lemma} In $[0,T]$, $Au(t)$ is Bochner integrable.
\end{lemma}

\begin{proof} 
The proof of Theorem 2.1 in \cite{D.} can be used to prove the Lemma. 
\end{proof}

\textbf{Remark 3.}  Introduce
$g^n(t)=g(t_i^n, u_i^n, {u'}_i^n)$. With this notation, equation (4) takes the form
\begin{equation*}
         \frac{d}{dt} Z^n(t) + AY^n(t) + \bar{D}_\alpha Z^n(t) = g^n(t). \tag{7}
 \end{equation*}
here $\frac{d}{dt}$ refers to the left derivative on $(0, T ]$. For any $t \in (0, T ]$
    \[
    \int_0^t AY^n(s)\,ds = -Z^n(t) + \int_0^t g^n(s)\,ds - \int_0^t \bar{D}_\alpha Z^n(s)\,ds. \tag{8} \\
    \]
\\\\
Now we are in a position to establish the following main result for the fractional differential equation with deviated argument.
 \section{ Main results}
\begin{theorem}
Assume that $-A$ be the infinitesimal generator of an analytic semigroup of contractions and that the assumptions $\boldsymbol{(H1)- (H4)}$ hold. Then, the fractional differential equation with deviated argument given by $(1)$--$(2)$ admits a unique strong solution.
\end{theorem} 

\begin{proof} By Remark 3, for all $x^* \in B^*$, we obtain
\begin{align}
\int_0^t \langle AY^n(s), x^* \rangle\,ds &= -\langle Z^n(t), x^* \rangle + \int_0^t \langle g^n(s), x^* \rangle\,ds \notag \\
&\quad - \int_0^t \langle \bar{D}_\alpha Z^n(s), x^* \rangle\,ds. \tag{9}
\end{align}

Considering the subsequence $n_k$ of $n$,
\begin{align}
\int_0^t \langle AY^{n_k}(s), x^* \rangle\,ds &= -\langle Z^{n_k}(t), x^* \rangle + \int_0^t \langle g^{n_k}(s), x^* \rangle\,ds \notag \\
&\quad - \int_0^t \langle \bar{D}_\alpha Z^{n_k}(s), x^* \rangle\,ds. \tag{10}
\end{align}

For $k \to \infty$, applying the bounded convergence theorem along with Lemma 3.5, Remark 2 and Remark 3, we deduce
\begin{align}
\int_0^t \langle Au(s), x^* \rangle\,ds &= -\langle u(t), x^* \rangle + \int_0^t \langle g(s,u(s),u(h(s,u(s)))), x^* \rangle\,ds \notag \\
&\quad - \int_0^t \langle D_\alpha u(s), x^* \rangle\,ds. \tag{11}
\end{align}

As $\int_0^t \langle D_\alpha u(s), x^* \rangle ds = \langle I^{1 - \alpha} u(t), x^* \rangle$, equation (11) takes the form:
\[
\langle u(t) + I^{1 - \alpha} u(t), x^* \rangle = -\int_0^t \langle Au(s), x^* \rangle ds + \int_0^t \langle g(s,u(s),u(h(s,u(s)))), x^* \rangle ds.
\]

Due to the integrands on the right-hand side are continuous and uniformly bounded for every $x^* \in B^*$, $\langle u(t) + I^{1 - \alpha} u(t), x^* \rangle$ is continuously differentiable. Moreover, since $Au(t)$ is Bochner integrable, the strong derivative of $u(t) + I^{1 - \alpha} u(t)$ exists almost everywhere on $[0, T]$. Therefore,
\[
\frac{d}{dt} \left( u(t) + I^{1 - \alpha} u(t) \right) = -Au(t) + g(t,u(t),u(h(t,u(t)))) \ \text{a.e. on } [0, T].
\]

Moreover, as the function $u(t)$ is continuous, $I^{1 - \alpha} u(t)$ is differentiable \cite{I. Podlubny} and thus $u(t)$ is differentiable.\\
\indent
So, we have
\[
\frac{du}{dt} + D_\alpha u(t) + Au(t) = g(t,u(t),u(h(t,u(t)))), \quad \text{a.e. } t \in [0, T].
\]
Thus, $u(t)$ is a strong solution to the problem $(1)-(2)$.
\\
\indent
Now, we establish the uniqueness of the solution. Suppose $u_1$ and $u_2$ are two strong solutions, then
\[
\frac{dw}{dt} + D_\alpha w(t) + Aw(t) = g(t,u_1(t),u_1(h(t,u_1(t))))-g(t,u_2(t),u_2(h(t,u_2(t)))),
\]
where $w = u_1 - u_2$.
Suppose,
\[
G(t) = g(t,u_1(t),u_1(h(t,u_1(t))))-g(t,u_2(t),u_2(h(t,u_2(t))))
\]
and $T(t)$ denote the semigroup generated by $-A$. Then
\[
w(t) = - \int_0^t T(t-s) D_\alpha w(s) ds + \int_0^t T(t-s) G(s) ds. \tag{12}
\]

Since $-A$ is the infinitesimal generator of analytic semigroup and $w(t)$ is differentiable a.e., differentiating equation (12), yields
\begin{align}
w'(t) &= - D_\alpha w(t) + G(t) + \int_0^t AT(t-s) D_\alpha w(s)\,ds \notag \\
&\quad - \int_0^t AT(t-s) G(s)\,ds. \tag{13}
\end{align}

Here
\[
D_\alpha w(t) = \frac{1}{\Gamma(1 - \alpha)} \frac{d}{dt} \int_0^t \frac{w(p)}{(t-p)^\alpha} dp = \frac{1}{\Gamma(1 - \alpha)} \int_0^t \frac{w'(p)}{(t - p)^\alpha} dp. \tag{14}
\]

Substituting (13) into (14) yields
\begin{align}
D_\alpha w(t) &= \frac{1}{\Gamma(1 - \alpha)} \int_0^t \frac{(-D_\alpha w(s) + G(s))}{(t - s)^\alpha} ds \notag \\
&\quad + \frac{1}{\Gamma(1 - \alpha)} \int_0^t \int_s^t \frac{1}{(t - p)^\alpha} A T(p - s) D_\alpha w(s)\, dp\, ds \notag \\
&\quad - \frac{1}{\Gamma(1 - \alpha)} \int_0^t \int_s^t \frac{1}{(t - p)^\alpha} A T(p - s) G(s)\, dp\, ds. \tag{15}
\end{align}

As shown in \cite{ashyralyev}, there is a constant $M>0$ s.t.
\begin{equation}
\left\| \frac{1}{\Gamma(1 - \alpha)} \int_s^t  \frac{1}{(t-p)^ \alpha} A T(p - s)\, dp \right\| \leq \frac{M}{(t - s)^\alpha}. \tag{16}
\end{equation}

From the previous equation (15) and (16), we get
\[
\|D_\alpha w(t)\| \leq M \int_0^t \frac{\|D_\alpha u(s)\|}{(t - s)^\alpha} ds + M \int_0^t \frac{\|G(s)\|}{(t - s)^\alpha} ds.
\]

Next, we proceed to estimate of $\|G(t)\|$ based on \textbf{(H2)} and \textbf{(H4)},
\begin{align*}
\|G(t)\| &\leq \left\| g(t,u_1(t),u_1(h(t,u_1(t))))-g(t,u_2(t),u_2(h(t,u_2(t))))\right\| \\
& \leq L_1\left\| u_1(t)-u_2(t) \right\|+L_1 \left\| u_1(h(t,u_1(t)))-u_2(h(t,u_2(t))) \right\| \\
& \leq L_g \left\| u_1(t)-u_2(t)\right\| \\
& \leq L_g \left\| w\right\|_t, 
\end{align*}
here $L_1 \ \text{and} \ L_g$ be the some constants and $\|w\|_t = \displaystyle \sup_{0 \leq s \leq t} \|w(s)\|$. This yields
\[
\|D_\alpha w(t)\| \leq M_1\|w\|_t + M \int_0^t \frac{\|D_\alpha w(s)\|}{(t - s)^\alpha} ds.
\]

By Lemma 2.6, we get $\|D_\alpha w(t)\| \leq C \|w\|_t$. Utilizing the accretivity property of $A$, we get
\begin{align}
\left\langle \frac{dw(t)}{dt}, Jw(t) \right\rangle &= \langle G(t) - D_\alpha w(t) - Aw(t), Jw(t) \rangle \notag \\
&\leq \langle G(t) - D_\alpha w(t), Jw(t) \rangle \notag \\
&\leq (\|G(t)\| + \|D_\alpha w(t)\|) \|w(t)\| \notag \\
&\leq M \|w\|_t^2. \tag{17}
\end{align}

In accordance with Lemma  $1.3$ of \cite{T. Kato}, we used that
\[
\frac{d}{dt} \|w(t)\|^2 = 2 \left\langle \frac{dw(t)}{dt}, Jw(t) \right\rangle .
\]

Using equation $(17)$ and integrating from $0$ to $t$, we obtain
\[
\|w(t)\|^2 \leq 2M \int_0^t \|w\|_s^2 ds.
\]

Therefore
\[
\|w\|_t^2 \leq 2M \int_0^t \|w\|_s^2 ds.
\]

By Gronwall's inequality, we obtain
\[
\|w\|_t = 0 \quad \text{for } t \in [0, T].
\]
Hence \( w(t) = 0 \). This completes the proof of the theorem.

\end{proof}

\section{Example}

We now illustrate the applicability of our result through the following problem, 
\begin{equation*}
    \frac{\partial {u(t,x)}}{\partial t}  + \frac{\partial^\alpha u(t,x)}{\partial t^\alpha} - \frac{\partial^2 u(t,x)}{\partial x^2}= sin t + \frac{1}{2}(tan^{-1}(u(t,x)) +tan^{-1}(u(h(t,u(t)),x)),\tag{18}\\
\end{equation*}
on the domain $\quad  0 \leq x \leq 1, \ 0 < t \leq T$,
the system is subject to the initial condition $u(0,x)=0$ on $[0,1]$ and boundary conditions $u(t,0)=u(t,1)=0$. Here, $0<\alpha<1$ and $\frac{\partial^ \alpha}{\partial t^\alpha}$ denotes the Riemann-Liouville fractional derivative of order $\alpha$ on $L^2([0,1]\times (0,T])$.
\\
\indent   
Let us choose the Banach space, \( B = L^2[0,1] \) and define the operator \( A \) by \( Au = - \frac{\partial ^2 u}{\partial x^2} \) with domain 
$
D(A) = \{u(\cdot) \in B : u, u' \text{ are absolutely continuous, } u'' \in B \text{ and } u(0) = u(1) = 0\}$.
It follows that \( -A \) generates an analytic semigroup $T(t)$ on  $L^2([0,1])$. Therefore, by Theorem 2.3.3 in the referenced work \cite{18}, the resolvent operator \( (I + A)^{-1} \) is compact.
We now proceed to define the associated function,
$ v : [0,T] \rightarrow X,$
s.t. \( v(t)(x) = v(t,x) \) and the function 
  \( g : [0,T]\times B \times B \rightarrow B \) be a continuous function satisfying the following condition
    \[
    \|g(t_1,y_1,y_2) - g(t_2,z_1,z_2)\| \leq L_g (|t_1 - t_2|+\|y_1-z_1\|+\|y_2-z_2\|), 
    \]
 $\quad \forall t_1, t_2 \in [0,T] \ \text{and}\ \forall y_1,y_2,z_1,z_2 \in B$.
\\

For $\alpha \in (0,1)$, the Riemann-Liouville fractional  derivative is given by:
\[D^\alpha y(t)=\dfrac{1}{\Gamma(1-\alpha)}\dfrac{d}{dt}\int_0^t \dfrac{y(s)}{(t-s)^{\alpha}}ds.\]
This can be interpreted in $B=L^2 ([0,1])$.
\\
Here
\[g(t,y_1,y_2)(x)=sin(t)+\frac{1}{2}(tan^{-1}y_1(x))+tan^{-1}y_2(x))\]

Then, $g:[0,T]\times B \times B \rightarrow B$ be a continuous function satisfying the Lipschitz condition.
Therefore, the assumptions \textbf{(H1)-(H4)} hold.\\
\indent
Then $(18)$ can be rewritten as 
\[ \dfrac{du}{dt}+ D_\alpha {u(t)}+Au(t)=g(t,u(t),u(h(t,u(t)))),\tag{19}\]
\[u(0)=u_0.\tag{20}\]

Since all the assumptions of Theorem $4.1$ are satisfied, the existence of a unique strong solution of $(19)-(20)$ guarantees the existence of a strong solution of the problem $(18)$.

\section{Funding}
There is no  financial or non-financial interest involved in this work.

\section{Data availability}
This manuscript has no associated data.

\section{Conflict of interest} The author declares no competing interests.
\section{Compliance with Ethical Standards}
This article does not contain any studies with human participants or animals performed by the authors.


\bibliographystyle{amsplain}

\end{document}